\documentclass{article}
\usepackage[margin=1.5in]{geometry}
\usepackage{amsmath,amsthm,amssymb}
\usepackage[hidelinks]{hyperref}
\newcommand{\Z}{\mathbf{Z}}
\newtheorem{theorem}{Theorem}[section]
\newtheorem{lemma}[theorem]{Lemma}
\newtheorem{corollary}[theorem]{Corollary}
\title{A totally minimal and totally expansive subshift}
\author{Ville Salo}
\date{December 2026}
\begin{document}
\maketitle
\begin{abstract}
Artigue recently constructed an infinite almost minimal subshift for which all positive powers of the shift have a common expansivity constant. We give a totally minimal example. In fact, each point of our binary subshift is determined by its restriction to any bi-infinite arithmetic progression of nonzero step.
\end{abstract}

\section{Introduction}

Let $T$ be a homeomorphism of a compact metric space $(X,d)$. We call $\epsilon>0$ an \emph{expansivity constant} for $T$ if
\[
  d(T^j x,T^j y)<\epsilon \quad\text{for all }j\in\Z
  \quad\Longrightarrow\quad x=y.
\]
If such a constant exists, $T$ is \emph{expansive}. Every positive power of an expansive homeomorphism is expansive \cite{Utz}. It is a natural question how the best constants change with the exponent. Here the \emph{best expansivity constant} is the supremum of all expansivity constants for the given metric. Sun \cite{Sun} studied their exponential rate of decay, and Artigue, Ferrari and Groisman \cite{AFG} related this decay to doubly asymptotic pairs.

We call $(X,T)$ \emph{totally expansive} if a single $\epsilon>0$ works for every $T^n$, $n\geq 1$. The name is suggested by total transitivity, where every positive power is transitive. Since expansivity already passes to every positive power, the extra requirement here is that the \emph{same} constant works for all of them. By uniform equivalence of compatible metrics on $X$, this property is independent of the metric.

A totally expansive system $X$ has zero topological entropy. Indeed, as observed in \cite[Section~1]{Artigue}, a finite open cover of mesh less than $\epsilon$ is a generator for each $T^n$, so if the cover has $k$ elements then
$n h_{\rm top}(T)=h_{\rm top}(T^n)\leq\log k$ for every $n$.
Fathi \cite[Corollary~5.5]{Fathi} proved that a compact metric space admitting an expansive homeomorphism of zero topological entropy has topological dimension zero. Thus $X$ is zero-dimensional. Coding by a finite clopen partition of mesh less than $\epsilon$ gives a conjugacy to a subshift.

Artigue \cite[Theorem~1.2]{Artigue} constructed an infinite totally expansive binary subshift whose only proper nonempty subsystem is a fixed point. We show that one can dispense with this last subsystem as well.

Write $\sigma$ for the \emph{left shift}, $(\sigma x)_j=x_{j+1}$. A \emph{binary subshift} is a closed subset of $\{0,1\}^{\Z}$ invariant under $\sigma$ and $\sigma^{-1}$. It is \emph{minimal} if it is nonempty and every two-sided orbit is dense in it. It is \emph{totally minimal} if $\sigma^n$ acts minimally on it for every $n\geq1$. For $n\geq1$ define the \emph{sampling map}
\[
  \pi_n:\{0,1\}^{\Z}\longrightarrow\{0,1\}^{\Z},
  \qquad \pi_n(x)_j=x_{nj}.
\]
\begin{theorem}\label{thm:Main}
There exists an infinite totally minimal binary subshift $X$ such that $\pi_n|_X$ is injective for every $n\geq1$.
\end{theorem}

Applying the theorem to shifts of $x$ and $y$ gives the same conclusion for sampling on any coset of $n\Z$.

The proof follows the usual method of constructing minimal subshifts. We start with a finite set of words (two in our case) and inductively build new words by concatenating copies of the previous ones. We call the two words obtained at the $i$th stage the \emph{level-$i$ words} and denote them by $u_i$ and $v_i$.

\begin{corollary}
There exists an infinite binary subshift which is both totally minimal and totally expansive. In the usual symbolic metric, the best expansivity constant of every positive power is $1$.
\end{corollary}
\begin{proof}
In the usual metric $d(x,y)=2^{-\min\{|j|:x_j\ne y_j\}}$ for $x\ne y$, distance less than $1$ forces agreement at the origin. Thus if $d(\sigma^{nj}x,\sigma^{nj}y)<1$ for every $j\in\Z$, then $\pi_n(x)=\pi_n(y)$. Theorem~\ref{thm:Main} gives $x=y$. Since $X$ has more than one point and $d\leq1$, no larger constant works.
\end{proof}

\section{Idea and overview}

We start with $u_1=100$ and $v_1=10$. We maintain the following properties.
\begin{enumerate}\setlength{\itemsep}{1pt}\setlength{\parsep}{0pt}
\item\label{it:pairs} Each of $u_i u_i$, $u_i v_i$, $v_i u_i$ and $v_i v_i$ occurs in both $u_{i+1}$ and $v_{i+1}$.
\item\label{it:primes} For every $i$, the lengths $|u_i|$ and $|v_i|$ are distinct primes. In particular, they are coprime.
\item\label{it:primitive} Both words are \emph{primitive}, meaning that $u_i^\Z$ and $v_i^\Z$ have least periods $|u_i|$ and $|v_i|$, respectively.
\item\label{it:coprime} For each fixed $n\geq 1$, both $|u_i|$ and $|v_i|$ are coprime to $n$ for all sufficiently large $i$.
\item\label{it:runs} Both $u_{i+1}$ and $v_{i+1}$ are concatenations of powers of $u_i$ and $v_i$, each with exponent at least $i(|u_i|+|v_i|)$.
\end{enumerate}

Our subshift, in the end, will consist of infinite concatenations of such words, or equivalently, configurations whose finite subwords appear in words of the form $u_i$ (for $i$ depending on the subword). It is well known that the first property gives minimality for such a subshift (Lemma~\ref{lem:min}). For total minimality, fix $n\geq 1$. For large $i$, any $n$ consecutive copies of $u_i$ in a run start in all residue classes modulo $n$, since $\gcd(n,|u_i|)=1$. Thus every word occurring in $u_i$ occurs in all residue classes.

Before delving into the details of the construction, we outline how to recover a configuration from its samples on $n\Z$. Put $a=|u_i|$ and $b=|v_i|$. For large $i$, property~\ref{it:runs} ensures that every point consists of runs of $u_i$ and $v_i$ of length much greater than $L=n(a+b)$.

Sampling every $n$th symbol preserves the least periods of the periodic points $u_i^\Z$ and $v_i^\Z$ by coprimality. Thus by Fine--Wilf, $a+b$ consecutive samples within a run distinguish the two types of run, and they also determine the phase since they visit every residue class modulo the period. This locates each change of type to within $L$ positions. If two configurations agree on $n\Z$ and one has a boundary at $t$, the other must have a boundary in $(t-L,t+L)$. Indeed, $[t-L,t)$ and $[t,t+L)$ each contain exactly $a+b$ samples, and these give different run types.

Just outside $(t-L,t+L)$ on either side we read off the same phases in both configurations. Since each run consists of whole copies, the boundaries agree modulo $a$ and modulo $b$, hence modulo $ab$. But $n$ is fixed and $a,b\to\infty$, so eventually $L<ab$ and the boundaries coincide.

\section{Construction}

We now give the details of the construction. Given $u_i,v_i$ of distinct prime lengths $a,b$, respectively, put $n_i=i(a+b)$ and set
\begin{align*}
 u_{i+1}&=v_i^{n_i}u_i^{m_i}v_i^{n_i+r_i},\\
 v_{i+1}&=v_i^{n_i}u_i^{m_i'}v_i^{n_i+r_i'}.
\end{align*}
We require $m_i,m_i'\geq i n_i$ and $0\leq r_i,r_i'<a$. To obtain a prime length, choose a prime
\[
 p>(2n_i+a)b+i n_i a.
\]
Since $b$ is invertible modulo $a$, there is a unique $0\leq r_i<a$ with $(2n_i+r_i)b\equiv p\pmod a$. Then $m_i=(p-(2n_i+r_i)b)/a$ works. Use a different such prime for the primed exponents.

All three exponents are at least $n_i\geq 2$, giving properties~\ref{it:pairs} and~\ref{it:runs}. Our choice of two distinct primes gives property~\ref{it:primes}. Since both lengths tend to infinity, we also have property~\ref{it:coprime}. Finally, each word contains both symbols, so the least period of its bi-infinite repetition divides its prime length and cannot be one. This proves property~\ref{it:primitive}.

\medskip\noindent\textit{Remark.} We could slightly simplify the definition of the words $u_{i+1},v_{i+1}$ by using just two runs, $u_i^m v_i^k$, with different exponents for the two new words. Indeed, moving the initial copies of $v_i$ to the end preserves the lengths. The pair $v_i u_i$ then occurs across every join of level-$(i+1)$ words, so all four pairs occur in both level-$(i+2)$ words. The proof below goes through with this change of index. We prefer three runs because every change of type then occurs strictly inside a level-$(i+1)$ word.

We include the following standard lemma for completeness.

\begin{lemma}\label{lem:min}
Let $X$ consist of the points all of whose finite factors occur in some $u_i$, where $i$ may depend on the factor. Then $X$ is an infinite minimal subshift. Every point of $X$ is a bi-infinite concatenation of level-$i$ words for each $i$.
\end{lemma}
\begin{proof}
Let $X_i$ be the \emph{renewal system} generated by $\{u_i,v_i\}$ in the terminology of Lind and Marcus \cite[p.~432]{LM}. Thus $X_i$ consists of all bi-infinite concatenations of $u_i$ and $v_i$, with the origin allowed anywhere in a word. This is compact. Indeed, concatenate a two-sided sequence of word choices with a cut at zero, a continuous operation since the words are nonempty, and take the union of the translates by offsets from $0$ to $\max(|u_i|,|v_i|)-1$. The $X_i$ are nonempty nested subshifts.

We have $X=\bigcap_i X_i$. For fixed $i$, every finite window of $x\in X$ occurs in some $u_j$ with $j\geq i$, since each $u_j$ occurs in $u_{j+1}$. Repeating this word gives, after shifting, a point of $X_i$ matching the window. Thus $x\in X_i$ by closedness. Conversely, for a point in the intersection, take $i$ so large that both words are longer than the window. The window lies in at most two consecutive level-$i$ words, and every such pair occurs in $u_{i+1}$.

Compactness now gives $X\ne\varnothing$. Each factor of $u_i$ occurs in both level-$(i+1)$ words, hence with bounded gaps in every point of $X$. This proves minimality and shows that every $u_i$ occurs in $X$.

If $X$ were finite, some $p\geq1$ would be a period of every point. Choose $i$ with $a=|u_i|>p$. Since $u_i^2$ occurs in $u_{i+1}$, comparing positions $j$ and $j+p$ for $0\leq j<a$ in this square gives period $p$ for $u_i^\Z$, a contradiction.
\end{proof}

\section{Recovering the boundaries}

\begin{proof}[Proof of Theorem~\ref{thm:Main}]
Take $X$ from Lemma~\ref{lem:min}. Fix $n\geq1$ and suppose $x,y\in X$ agree on $n\Z$. Choose $i$ large enough that $a=|u_i|$ and $b=|v_i|$ both exceed $n$ and, with $L=n(a+b)$,
\[
 L<ab,\qquad \min(m_i a,m_i'a,n_i b)>4L.
\]
This is possible since $L/(ab)=n/a+n/b\to0$ and the ratio of the minimum to $L$ is at least $i\min(a,b)/n$. Since $a$ and $b$ are distinct primes greater than $n$, the integers $a,b,n$ are pairwise coprime. For the rest of the proof, this coprimality and the primitivity of the words suffice in place of primality.

Decompose each point into level-$(i+1)$ words and expand these as in the construction. A \emph{run} is a maximal string of consecutive copies of the same level-$i$ word in this decomposition. In particular, the final copies of $v_i$ in one level-$(i+1)$ word and the initial copies in the next form a single run. Each run has length greater than $4L$. A \emph{boundary} is the first position of a new run. We fix the decompositions throughout and need no uniqueness assumption. The \emph{type} of a run is the word being repeated, and its \emph{phase} is the residue class of the copy starts modulo the length of that word.

\medskip\noindent
\emph{Reading a run.}
On any half-open interval of length $L$ contained in one run of each point, the two runs have the same type and phase. Indeed, the interval contains exactly $a+b$ consecutive samples $k,k+n,\ldots,k+(a+b-1)n$ with $k\in n\Z$. The fact that these samples distinguish the two types is an application of the Fine--Wilf theorem \cite[Theorem~1]{FW}. Since $a$ and $b$ are coprime, the theorem would give the same conclusion with $a+b-1$ samples. We do not need the sharp bound and include the short argument for $a+b$ samples.

If the types differed, the run of period $b$ would give equal symbols at
\[
 k+jn\quad\text{and}\quad k+(j+b)n \qquad(0\leq j<a).
\]
In the run of period $a$ the first positions cover all residues modulo $a$. Hence translation by $bn$ preserves its entire periodic extension. Since $\gcd(bn,a)=1$, iterating this translation on the periodic extension visits every residue modulo $a$, forcing $u_i$ to be constant. If the two types agree and have period $q\in\{a,b\}$, the first $q$ samples cover all residues modulo $q$, so the periodic extensions agree. As $q$ is the least period, the copy starts in the two runs are congruent modulo $q$.

\medskip\noindent
\emph{Matching boundaries.}
Let $t$ be a boundary in $x$. If $y$ has no boundary in $(t-L,t+L)$, then a single run in $y$ covers $[t-L,t+L)$. Applying the preceding observation to the two halves forces this run to have both types. Thus there is a boundary $s$ in $y$ with $|s-t|<L$, unique by the run length bound.

The intervals
\[
 [t-2L,t-L)\qquad\text{and}\qquad[t+L,t+2L)
\]
lie in the runs immediately to the left and right, respectively, of the corresponding boundaries in both points. Thus the orientations agree. Each boundary is a copy start for the periodic extension on either side, since the preceding run ends with a complete copy. Phase agreement on the two intervals therefore gives
\[
 s\equiv t\pmod a,\qquad s\equiv t\pmod b.
\]
Consequently $ab\mid(s-t)$, and $|s-t|<L<ab$ gives $s=t$. Interchanging $x$ and $y$ shows that their boundary sets coincide. Between consecutive boundaries both points repeat the same word from the same start, proving $x=y$.

\noindent
\emph{Total minimality.}
Finally, fix $n\geq1$ and a word $w$ in the language of $X$. Choose $i$ so large that $w$ occurs in $u_i$, $\gcd(n,|u_i|)=1$ and $m_i,m_i'\geq n$. Both level-$(i+1)$ words contain $u_i^n$. Taking the same occurrence of $w$ in each of these $n$ copies gives starting positions in every residue class modulo $n$. Now let $x\in X$ and consider a cylinder prescribing $w$ at coordinate $r$. In any level-$(i+1)$ word of $x$ we find an occurrence starting at $r+jn$ for some $j\in\Z$, so $\sigma^{jn}x$ belongs to the cylinder. Hence every $\sigma^n$-orbit is dense in $X$.
\end{proof}

\section*{Formalization}
Theorem~\ref{thm:Main} is proved in Lean as \href{https://github.com/vosalo/minimal_total_expansive}{\texttt{SamplingSubshift.minimal\_sampling}}~\cite{Lean}. Mathlib v4.28.0, the version we used, has no definition of expansivity for homeomorphisms. We therefore first give two formulations of the theorem in terms of injectivity of the sampling maps. Terms left undefined below have their standard meanings in Lean and Mathlib.
\par\smallskip
{\footnotesize\ttfamily\raggedright
abbrev Configuration := $\mathbb Z$ $\to$ Bool\par
def shift (k : $\mathbb Z$) (x : Configuration) : Configuration := fun i => x (i + k)\par
def sample (n : $\mathbb N$) (x : Configuration) : Configuration := fun i => x (i * n)\par
\smallskip
def MainStatement : Prop :=\par
\hspace*{2ex}-- {\rmfamily\itshape X is a closed, nonempty, infinite set of binary configurations.}\par
\hspace*{2ex}$\exists$ X : Set Configuration, IsClosed X $\land$ X.Nonempty $\land$ X.Infinite $\land$\par
\hspace*{4ex}-- {\rmfamily\itshape Every integer shift sends points of X into X.}\par
\hspace*{4ex}($\forall$ k : $\mathbb Z$, $\forall$ x $\in$ X, shift k x $\in$ X) $\land$\par
\hspace*{4ex}-- {\rmfamily\itshape For each $n>0$, Set.range is the orbit of x under the n-th power.}\par
\hspace*{4ex}-- {\rmfamily\itshape Every such orbit is dense in X (total minimality).}\par
\hspace*{4ex}($\forall$ n : $\mathbb N$, 0 $<$ n $\to$ $\forall$ x $\in$ X,\par
\hspace*{6ex}closure (Set.range (fun j : $\mathbb Z$ => shift (j * n) x)) = X) $\land$\par
\hspace*{4ex}-- {\rmfamily\itshape For each positive n, the samples on $n\mathbb Z$ determine x uniquely in X.}\par
\hspace*{4ex}($\forall$ n : $\mathbb N$, 0 $<$ n $\to$ Set.InjOn (sample n) X)\par
}
\par\smallskip
\noindent In \texttt{Dynamics.lean} we also prove the following version. Here \texttt{powerAction F n} acts at time $j$ by $F(jn)$. Mathlib's minimality predicate for this action is equivalent to the orbit-closure condition above for $n$.
\par\smallskip
{\footnotesize\ttfamily\raggedright\setlength{\parskip}{0pt}
theorem minimal\_sampling\_flow :\par
\hspace*{4ex}$\exists$ X : Set Configuration, IsClosed X $\land$ X.Infinite $\land$ CompactSpace X $\land$\par
\hspace*{6ex}$\exists$ F : Flow $\mathbb Z$ X,\par
\hspace*{8ex}($\forall$ k : $\mathbb Z$, $\forall$ x : X, (F.toHomeomorph k x).val = shift k x.val) $\land$\par
\hspace*{8ex}($\forall$ n : $\mathbb N$, 0 $<$ n $\to$\par
\hspace*{10ex}letI := powerAction F n\par
\hspace*{10ex}AddAction.IsMinimal $\mathbb Z$ X) $\land$\par
\hspace*{8ex}$\forall$ n : $\mathbb N$, 0 $<$ n $\to$ Set.InjOn (sample n) X\par
}

\subsection*{Expansivity}
In \texttt{Expansivity.lean} we define expansivity and total expansivity for a homeomorphism $T$ of a metric space $Y$. We write \texttt{iterateZ T j x} for $T^j x$, using the inverse for negative $j$, and \texttt{power T n} for the homeomorphism $T^n$. The order of the quantifiers in the last definition makes the constant independent of $n$.
\par\smallskip
{\footnotesize\ttfamily\raggedright\setlength{\parskip}{0pt}
def IsExpansivityConstant (T : Y $\simeq_{\mathrm{t}}$ Y) ($\varepsilon$ : $\mathbb R$) : Prop :=\par
\hspace*{2ex}0 $<$ $\varepsilon$ $\land$ $\forall$ x y : Y, ($\forall$ j : $\mathbb Z$,\par
\hspace*{4ex}dist (iterateZ T j x) (iterateZ T j y) $<$ $\varepsilon$) $\to$ x = y\par
\smallskip
def IsExpansive (T : Y $\simeq_{\mathrm{t}}$ Y) : Prop :=\par
\hspace*{2ex}$\exists$ $\varepsilon$ : $\mathbb R$, IsExpansivityConstant T $\varepsilon$\par
\smallskip
def IsTotallyExpansive (T : Y $\simeq_{\mathrm{t}}$ Y) : Prop :=\par
\hspace*{2ex}$\exists$ $\varepsilon$ : $\mathbb R$, $\forall$ n : $\mathbb N$, 0 $<$ n $\to$ IsExpansivityConstant (power T n) $\varepsilon$\par
}

\par\medskip\noindent
For a binary configuration $x$, we form the sequence of pairs $(x_r,x_{-r})_{r\geq 0}$. For $x\ne y$, the first disagreement between their sequences occurs at the least $|i|$ with $x_i\ne y_i$. Pulling back Mathlib's first-difference metric on these sequences gives precisely the symbolic metric of Corollary~1.2, with the product topology.
\par\smallskip
\noindent The following theorem states that the shift is totally expansive and that $1$ is the optimal expansivity constant for every positive power of the shift. Here \texttt{IsGreatest} means that $1$ itself is an expansivity constant and no larger constant works.
\par\smallskip
{\footnotesize\ttfamily\raggedright\setlength{\parskip}{0pt}
theorem optimal\_total\_expansivity :\par
\hspace*{4ex}$\exists$ X : Set Configuration, IsClosed X $\land$ X.Infinite $\land$ CompactSpace X $\land$\par
\hspace*{6ex}$\exists$ F : Flow $\mathbb Z$ X,\par
\hspace*{8ex}($\forall$ k : $\mathbb Z$, $\forall$ x : X, (F.toHomeomorph k x).val = shift k x.val) $\land$\par
\hspace*{8ex}($\forall$ n : $\mathbb N$, 0 $<$ n $\to$\par
\hspace*{10ex}letI := powerAction F n\par
\hspace*{10ex}AddAction.IsMinimal $\mathbb Z$ X) $\land$\par
\hspace*{8ex}IsTotallyExpansive (F.toHomeomorph 1) $\land$\par
\hspace*{8ex}$\forall$ n : $\mathbb N$, 0 $<$ n $\to$\par
\hspace*{10ex}IsGreatest $\{$$\varepsilon$ : $\mathbb R$ |\par
\hspace*{12ex}IsExpansivityConstant (power (F.toHomeomorph 1) n) $\varepsilon$$\}$ 1\par
}
\par\smallskip
\noindent For the proof, put $T=F(1)$. Lean first verifies $(T^n)^j=F(jn)$ for $j\in\Z$. If the two iterates are at distance less than $1$ for every $j$, they agree at the origin, so the two original points agree on $n\Z$. Injectivity of $\pi_n$ gives equality. Conversely, for $\epsilon>1$ any two distinct points stay at distance less than $\epsilon$ at all times, since every distance is at most $1$.

\section*{Use of AI}
The author found the construction and wrote the original argument by hand. ChatGPT assisted with checking the argument, expanding the proofs and preparing the references. ChatGPT and AgentFormers performed the Lean formalization.

\end{document}